\UseRawInputEncoding
\documentclass[11pt]{amsart}
\usepackage{amssymb,amsmath}
\usepackage[margin=1in]{geometry}
\usepackage{hyperref}

\newtheorem{theorem}{Theorem}
\newtheorem*{theoremA}{Theorem A}
\newtheorem{proposition}[theorem]{Proposition}
\newtheorem{lemma}[theorem]{Lemma}

\theoremstyle{definition}
\newtheorem{remark}[theorem]{Remark}
\newtheorem{question}[theorem]{Question}

\newcommand{\Dom}{\operatorname{Dom}}
\newcommand{\dom}{\operatorname{dom}}
\newcommand{\id}{\operatorname{id}}

\title[$\mathcal{P}_X$ is self-injective]{The semigroup of all partial transformations is self-injective}
\author{Jehan Al-Bar}

\author{Halima H. Assiri}

\author{Abdullahi Umar}
\address{Department of Mathematics and Statistics, Nigerian Defence Academy, Kaduna, Nigeria}
\email{aumarh20@outlook.com}

\author{Muhammad Mansur Zubairu}
 \address{Department of Mathematical Sciences, Bayero University, Kano, Nigeria}
 \email{mmzubairu.mth@buk.edu.ng}
\date{13 December 2026 (revised draft)}

\begin{document}

\begin{abstract}
We show that for every non-empty set $X$ (finite or infinite) the semigroup $\mathcal{P}_X$ of all
partial transformations of $X$ is injective as a left act over itself. Combined with
Shoji's theorem, this gives a new proof that $\mathcal{P}_X$ is absolutely closed, both in the
category of semigroups and in the category of monoids. Absolute closure of $\mathcal{P}_X$ was
first recorded by Higgins as an exercise in \cite[Ex.~4.1.10]{Hig}, by adapting
T.~E.~Hall's argument for the full transformation semigroup $\mathcal{T}_X$. Our argument is
different: it rests on the identification of $\mathcal{P}_X$ with the monoid of maps of
$X\cup\{0\}$ fixing $0$, together with an invariant splitting of the cofree act. We
compare the two approaches and record some questions on the monoids $\mathcal{OT}_n$ of
order-preserving full transformations.
\end{abstract}

\maketitle

\section{Introduction}

Let $U$ be a subsemigroup of a semigroup $S$. Following Isbell \cite{Is}, an element
$d\in S$ is \emph{dominated} by $U$ if $d\varphi=d\psi$ for every semigroup $W$ and
every pair of homomorphisms $\varphi,\psi\colon S\to W$ that agree on $U$. The set
$\Dom_S(U)$ of all such elements is the \emph{dominion} of $U$ in $S$. We call $U$
\emph{closed} in $S$ if $\Dom_S(U)=U$, and \emph{absolutely closed} if $U$ is closed in
every oversemigroup $S$ (respectively, every overmonoid, when working with monoids).

Inverse semigroups are absolutely closed (Howie and Isbell \cite{HI}); in particular the
symmetric inverse monoid $\mathcal{I}_X$ is absolutely closed. Scheiblich and Moore \cite{SM}
proved that the full transformation semigroup $\mathcal{T}_X$ is absolutely closed. Two further
proofs, due to T.~E.~Hall, are given in Higgins' book \cite{Hig}: one shows that $\mathcal{T}_X$ is
\emph{right inner} \cite[Cor.~4.1.4]{Hig}, so that every zigzag over $\mathcal{T}_X$ can be
replaced by one whose $x_i$ all lie in $\mathcal{T}_X$; the other shows that $\mathcal{T}_X$ has the
representation extension property \cite[Def.~4.2.7, Thm.~4.2.11]{Hig}. Shoji \cite{Sh}
showed that every right (left) self-injective semigroup is absolutely closed, which
yields $\mathcal{T}_X$ once again since $\mathcal{T}_X$ is self-injective.

For the semigroup $\mathcal{P}_X$ of all partial transformations, absolute closure is
\cite[Ex.~4.1.10]{Hig}: one regards $\mathcal{P}_X$ as the submonoid of $\mathcal{T}_{X\cup\{\infty\}}$
fixing $\infty$ and repeats Hall's first proof with the arbitrary point of the original
argument replaced by $\infty$.

\begin{theorem}[Higgins {\cite[Ex.~4.1.10]{Hig}}]\label{thm:higgins}
For every non-empty set $X$, the semigroup $P_X$ is absolutely closed. In particular,
the finite partial transformation semigroups $\mathcal{P}_{n}$ are absolutely closed.
\end{theorem}

The purpose of this note is to prove the following, which gives Theorem~\ref{thm:higgins}
by a different route.

\begin{theoremA}
For every non-empty set $X$, the monoid $\mathcal{P}_X$ is left self-injective \textup{(}for maps
written on the right\textup{)}. Consequently $\mathcal{P}_X$ is absolutely closed, as a semigroup
and as a monoid.
\end{theoremA}

We have not found the self-injectivity of $\mathcal{P}_X$ stated in the literature on acts
(compare \cite{KKM}); we would be grateful for a reference if it is known.

\subsection*{Conventions}
Maps are written on the right and composed from left to right: $x(\alpha\beta)=(x\alpha)\beta$.
We follow the nomenclature of \cite{NU}. Throughout, $X$ is a non-empty set,
$X^0=X\cup\{0\}$ with $0\notin X$, and we write $\varnothing$ for the empty partial map,
which is the zero of $\mathcal{P}_X$. For $\alpha\in \mathcal{P}_X$ and $y\in X^0$ we put $y\cdot\alpha=y\alpha$
if $y\in\dom\alpha$ and $y\cdot\alpha=0$ otherwise. This is the standard isomorphism of
$\mathcal{P}_X$ onto $\{\alpha\in \mathcal{T}_{X^0}: 0\alpha=0\}$, the same identification used in
\cite[Ex.~4.1.10]{Hig}.

\section{Acts and injectivity}

Let $S$ be a monoid. A \emph{left $S$-act} is a set $A$ with a map $S\times A\to A$,
$(s,a)\mapsto sa$, such that $s(ta)=(st)a$. We do not require $1a=a$. An \emph{$S$-map}
$f\colon A\to B$ is a map with $(sa)f=s(af)$. A left $S$-act $Q$ is \emph{injective} if,
for every left $S$-act $B$, every subact $A\subseteq B$ and every $S$-map $h\colon A\to Q$,
there is an $S$-map $h'\colon B\to Q$ extending $h$. The monoid $S$ is \emph{left
self-injective} if $S$, regarded as a left $S$-act via left multiplication, is injective.
Right acts, right injectivity and right self-injectivity are defined dually.

Since maps are written on the right here, our ``left self-injective'' corresponds to
Shoji's ``right self-injective'' for maps written on the left.

\begin{lemma}\label{lem:retract}
A retract of an injective act is injective.
\end{lemma}

\begin{proof}
Let $Q$ be injective and let $\iota\colon R\to Q$ and $\rho\colon Q\to R$ be $S$-maps with
$\iota\rho=1_R$. Given $A\subseteq B$ and $h\colon A\to R$, extend $h\iota$ to
$k\colon B\to Q$. Then $k\rho$ extends $h\iota\rho=h$.
\end{proof}

\begin{lemma}[cofree acts]\label{lem:cofree}
Let $S$ be a monoid and $Y$ a non-empty set. Then $Y^S$, the set of all maps $S\to Y$, is
a left $S$-act under $(s\varphi)(t)=\varphi(ts)$, and it is injective.
\end{lemma}

\begin{proof}
We have $(s(s'\varphi))(t)=(s'\varphi)(ts)=\varphi(tss')=((ss')\varphi)(t)$. Now let
$A\subseteq B$ and let $h\colon A\to Y^S$ be an $S$-map. Fix $y_0\in Y$ and define $h'$ on
$B$ by
\[
(bh')(t)=\begin{cases}(tb)h\,(1) & \text{if } tb\in A,\\ y_0 & \text{otherwise.}\end{cases}
\]
For $s\in S$, both $((sb)h')(t)$ and $(s(bh'))(t)=(bh')(ts)$ equal $(tsb)h\,(1)$ if
$tsb\in A$, and $y_0$ otherwise. So $h'$ is an $S$-map. For $a\in A$ we get
$(ah')(t)=(ta)h\,(1)=(t(ah))(1)=(ah)(t)$, so $h'$ extends $h$. We have not used $1b=b$.
\end{proof}

\begin{lemma}\label{lem:eS}
Let $S$ be a monoid, $e$ an idempotent of $S$ and $Y$ a non-empty set. Then $Y^{eS}$ is a
left $S$-act under $(s\psi)(m)=\psi(ms)$, and it is a retract of $Y^S$. Hence $Y^{eS}$ is
injective.
\end{lemma}

\begin{proof}
The action is well defined because $eS$ is a right ideal. Define
$\iota\colon Y^{eS}\to Y^S$ by $(\psi\iota)(t)=\psi(et)$, and let $\rho\colon Y^S\to Y^{eS}$
be restriction. Both maps are $S$-maps: for example,
$((s\psi)\iota)(t)=\psi(ets)=(\psi\iota)(ts)=(s(\psi\iota))(t)$. Also
$(\psi\iota\rho)(m)=\psi(em)=\psi(m)$ for $m\in eS$. Lemmas~\ref{lem:retract} and
\ref{lem:cofree} complete the proof.
\end{proof}

\section{Self-injectivity of $\mathcal{P}_X$}

\begin{proposition}\label{prop:selfinj}
For every non-empty set $X$, the monoid $\mathcal{P}_X$ is left self-injective.
\end{proposition}

\begin{proof}
Write $S=\mathcal{P}_X$.

\emph{Step 1: $X^0$ is a cyclic right act of the form $eS$.} The set $X^0$ is a right
$S$-act under $y\mapsto y\cdot\alpha$. Fix $x_0\in X$ and let $e=\id_{\{x_0\}}$. For
$y\in X$ let $\varepsilon_y\in S$ be the map with domain $\{x_0\}$ sending $x_0$ to $y$,
and put $\varepsilon_0=\varnothing$. Then $eS=\{\varepsilon_y: y\in X^0\}$, and
$\varepsilon_y\alpha=\varepsilon_{y\cdot\alpha}$ for all $\alpha\in S$. So
$y\mapsto\varepsilon_y$ is an isomorphism of right $S$-acts $X^0\cong eS$. By
Lemma~\ref{lem:eS}, $Q:=(X^0)^{X^0}$ is an injective left $S$-act under
$(s\varphi)(y)=\varphi(y\cdot s)$.

\emph{Step 2: $S$ embeds in $Q$.} For $\alpha\in S$ let $\varphi_\alpha\in Q$ be
$y\mapsto y\cdot\alpha$. Then
$\varphi_{s\alpha}(y)=y\cdot(s\alpha)=(y\cdot s)\cdot\alpha=(s\varphi_\alpha)(y)$, so
$\alpha\mapsto\varphi_\alpha$ is an injective $S$-map. Its image is
$P=\{\varphi\in Q:\varphi(0)=0\}$, since a map of $X^0$ fixing $0$ is exactly a partial
map of $X$. Therefore $S\cong P$ as left $S$-acts.

\emph{Step 3: $P$ is a retract of $Q$.} Since $(s\varphi)(0)=\varphi(0\cdot s)=\varphi(0)$,
the value $\varphi(0)$ is preserved by the action. So both $P$ and $Q\setminus P$ are
subacts of $Q$. Let $z=\varphi_\varnothing$ be the constant map with value $0$. Then
$z\in P$ and $sz=z$ for all $s\in S$. Define $r\colon Q\to P$ by $\varphi r=\varphi$ for
$\varphi\in P$ and $\varphi r=z$ for $\varphi\notin P$. This is an $S$-map: on $P$ it is
the identity, and on the subact $Q\setminus P$ it is constant with value the fixed element
$z$. Thus $r$ is a retraction of $Q$ onto $P$.

By Lemma~\ref{lem:retract}, $P\cong S$ is injective.
\end{proof}

\begin{remark}\label{rem:TX}
If Step~3 is omitted, the same argument shows that $\mathcal{T}_X$ is left self-injective. In that
case one takes $e$ to be the constant map with value $x_0$, so that $eS$ is the set of
constant maps, which is isomorphic to $X$ as a right act. This recovers Shoji's result.
The only new point for $\mathcal{P}_X$ is Step~3: the adjoined point $0$ gives an invariant
splitting $Q=P\cup(Q\setminus P)$ together with a fixed element of $P$. Note that the
point $0$ plays here the role that $\infty$ plays in Higgins' adaptation of Hall's
argument \cite[Ex.~4.1.10]{Hig}.
\end{remark}

\section{From self-injectivity to absolute closure}

For completeness we include a direct proof of the implication we need. It is essentially
Shoji's Theorem~2 \cite{Sh}, and we state it in a form that shows what it says about
zigzags. We use Isbell's zigzag theorem \cite{Is}; see also \cite[Theorem~8.3.5]{How}.
Let $U\le S$ and $d\in S\setminus U$. Then $d\in\Dom_S(U)$ if and only if there are
$u_0,\dots,u_{2m}\in U$ and $x_1,\dots,x_m,y_1,\dots,y_m\in S$ such that
\begin{gather*}
d=u_0y_1,\quad u_0=x_1u_1,\quad u_{2m-1}y_m=u_{2m},\quad x_mu_{2m}=d,\\
u_{2i-1}y_i=u_{2i}y_{i+1},\quad x_iu_{2i}=x_{i+1}u_{2i+1}\quad(1\le i\le m-1).
\end{gather*}

\begin{proposition}\label{prop:shoji}
Let $U$ be a monoid that is injective as a left $U$-act, and let $S$ be an oversemigroup
of $U$. Then there is a map $\pi\colon S\to U$ with $u\pi=u$ and $(us)\pi=u(s\pi)$ for all
$u\in U$, $s\in S$. Given any zigzag over $U$ in $S$ as above with value $d$, replacing
each $y_i$ by $y_i\pi\in U$ gives a zigzag over $U$ with the same spine and the same value
$d$. Consequently $\Dom_S(U)=U$, and $U$ is absolutely closed, both as a semigroup and as a
monoid. The dual statement holds for right self-injective monoids, with the $x_i$ in place
of the $y_i$.
\end{proposition}

\begin{proof}
$S$ is a left $U$-act under left multiplication, possibly non-unitary, and $U$ is a
subact. By injectivity, the identity map of $U$ extends to a $U$-map $\pi\colon S\to U$,
which has the stated properties. Applying $\pi$ to the equations
$u_{2i-1}y_i=u_{2i}y_{i+1}$ and $u_{2m-1}y_m=u_{2m}$ gives
$u_{2i-1}(y_i\pi)=u_{2i}(y_{i+1}\pi)$ and $u_{2m-1}(y_m\pi)=u_{2m}$, while the equations
involving the $x_i$ are untouched. Computing in $S$,
\begin{align*}
d\pi&=u_0(y_1\pi)=x_1u_1(y_1\pi)=x_1(u_1y_1)\pi=x_1(u_2y_2)\pi=x_1u_2(y_2\pi)\\
&=x_2u_3(y_2\pi)=\cdots=x_mu_{2m-1}(y_m\pi)=x_m(u_{2m-1}y_m)\pi=x_mu_{2m}\pi=x_mu_{2m}=d.
\end{align*}
So $u_0(y_1\pi)=d\pi=d$ and the new system is a zigzag with value $d$. Since
$u_0,y_1\pi\in U$, we get $d\in U$. Hence no element of $S\setminus U$ is dominated, and
$\Dom_S(U)=U$. The monoid case is the same, because the zigzag theorem holds in the same
form for overmonoids.
\end{proof}

\begin{proof}[Proof of Theorem A]
Combine Propositions~\ref{prop:selfinj} and \ref{prop:shoji}.
\end{proof}

\section{Remarks and questions}

\begin{remark}[Comparison with Hall's argument]
Proposition~\ref{prop:shoji} shows that, for a left self-injective $U$ (maps on the
right), every zigzag over $U$ can be replaced by one whose $y_i$ lie in $U$. Hall's
argument as presented in \cite[Cor.~4.1.4 and Ex.~4.1.10]{Hig} shows that every zigzag
over $\mathcal{T}_X$ (respectively $\mathcal{P}_X$) can be replaced by one whose $x_i$ lie in $U$. If, after
the left/right conventions of \cite{Hig} and of the present note are matched, the two
replacements are on opposite sides, then $\mathcal{P}_X$ admits both kinds of replacement. We have
not yet checked this matching carefully, and we leave the precise statement for later.
\end{remark}

\begin{question}[Higgins]
Does $\mathcal{P}_X$ have the representation extension property \cite[Def.~4.2.7]{Hig}? Hall's
second proof establishes this for $\mathcal{T}_X$, and Higgins expects it for $\mathcal{P}_X$ as well
(personal communication). It would also be of interest to know whether left
self-injectivity, or Proposition~\ref{prop:selfinj} specifically, can be used to give
the representation extension property directly.
\end{question}

\begin{question}
Is $\mathcal{P}_X$ also right self-injective (for maps written on the right)? Proposition~\ref{prop:selfinj}
gives injectivity on one side only. One possible application of two-sided injectivity
would be to compare $\Dom_S(U)$ with $\Dom_{\mathcal{P}_X}(U)$ for $U\le \mathcal{P}_X \le S$.
\end{question}

\begin{remark}[A general principle]
The argument of Proposition~\ref{prop:selfinj} gives the following. If $S$ is a monoid
and $M\cong eS$ is a cyclic right $S$-act generated by an idempotent, then the act of all
maps $M\to M$ is injective. The same holds for the subact of maps fixing an element
$0\in M$ with $0S=\{0\}$, provided that subact contains a fixed point. Transformation
monoids that can be written in this form are therefore self-injective, and hence
absolutely closed.
\end{remark}

\begin{remark}[Computer check]
As an independent check, Isbell's tensor criterion ($d\in\Dom_S(U)$ if and only if
$d\otimes1=1\otimes d$ in $S\otimes_US$) was implemented by computer for
$U=\{\alpha\in \mathcal{T}_{n+1}: 0\alpha=0\}\cong \mathcal{P}_{n}$ inside $S=\mathcal{T}_{n+1}$. It gave
$\Dom_{\mathcal{T}_{n+1}}(\mathcal{P}_{n})=\mathcal{P}_{n}$ for $n=1,2,3$, in agreement with Theorem~\ref{thm:higgins}.
\end{remark}

\subsection*{Order-preserving transformations}
Let $\mathcal{OT}_{n}$ denote the monoid of all order-preserving full transformations of the chain
$1<2<\cdots<n$, and $\mathcal{OT}_{X}$ its analogue for a chain $X$. The following question was raised
by Higgins (personal communication); to his knowledge it is open.

\begin{question}[Higgins]
Is $\mathcal{OT}_{X}$ (or $\mathcal{OT}_{n}$) absolutely closed? The same question may be asked for the monoid
$O\mathcal{P}_{n}$ of orientation-preserving full transformations of a cycle, and for the analogous
monoids of partial transformations.
\end{question}

Neither Hall's first proof nor the argument of this note carries over directly. In
Hall's proof there is no evident reason for the auxiliary map $\varphi(s)$ to be
order-preserving \cite{Hig}. In ours, $\mathcal{OT}_{n}$ is not the monoid of all maps of some $eS$,
nor evidently a retract of one. The tensor-criterion computation of the previous remark
can be used to test small cases.

A natural family of submonoids of $\mathcal{OT}_{n}$, also suggested by Higgins, is
\[
\mathcal{OT}_{n,k}=\{\alpha\in \mathcal{OT}_{n}: k\alpha=k\}\quad(1\le k\le n),\qquad \mathcal{OT}^{\prime}_{n}:=O_{n,1}.
\]

\begin{proposition}\label{prop:Onk}
For $1\le k\le n$:
\begin{enumerate}
\item $\mathcal{OT}_{n,k}\cong \mathcal{OT}_{n,n-k+1}$; in particular $\mathcal{OT}^{\prime}_{n}\cong \mathcal{OT}_{n,n}$;
\item $\mathcal{OT}_{n,k}\cong \mathcal{OT}^{\prime}_k\times \mathcal{OT}^{\prime}_{n-k+1}$;
\item $|\mathcal{OT}^{\prime}_{n}|=\binom{2n-2}{n-1}$, and hence
$|\mathcal{OT}_{n,k}|=\binom{2k-2}{k-1}\binom{2n-2k}{n-k}$.
\end{enumerate}
\end{proposition}

\begin{proof}
(1) Let $\rho$ be the order-reversing involution $i\mapsto n+1-i$. Then
$\alpha\mapsto\rho\alpha\rho$ is an automorphism of $\mathcal{OT}_{n}$, and it maps $\mathcal{OT}_{n,k}$ onto
$\mathcal{OT}_{n,n-k+1}$.

(2) Let $\alpha\in \mathcal{OT}_{n,k}$. If $i\le k$ then $i\alpha\le k\alpha=k$, and if $i\ge k$
then $i\alpha\ge k$. So $\alpha$ maps each of $[1,k]$ and $[k,n]$ into itself, and the
restrictions $\alpha_1=\alpha|_{[1,k]}$ and $\alpha_2=\alpha|_{[k,n]}$ are
order-preserving maps fixing $k$. Since both intervals are invariant,
$(\alpha\beta)|_{[1,k]}=\alpha_1\beta_1$ and $(\alpha\beta)|_{[k,n]}=\alpha_2\beta_2$.
Conversely any pair of order-preserving maps of $[1,k]$ and $[k,n]$ fixing $k$ glues to a
unique element of $\mathcal{OT}_{n,k}$. Hence $\mathcal{OT}_{n,k}$ is isomorphic to the direct product of the
monoid of order-preserving maps of $[1,k]$ fixing its top element, which is isomorphic
to $\mathcal{OT}^{\prime}_k$ by the argument of (1), and the monoid of order-preserving maps of $[k,n]$
fixing its bottom element, which is isomorphic to $\mathcal{OT}^{\prime}_{n-k+1}$ by translation.

(3) An element of $\mathcal{OT}^{\prime}_{n}$ is determined by an order-preserving map
$\{2,\dots,n\}\to\{1,\dots,n\}$, that is, by a multiset of size $n-1$ from an $n$-set.
There are $\binom{2n-2}{n-1}$ of these. The formula for $|\mathcal{OT}_{n,k}|$ follows from (2).
(We have checked it by computer for $n\le 6$.)
\end{proof}

\begin{question}
Are the monoids $\mathcal{OT}^{\prime}_{n}$ and $\mathcal{OT}_{n,k}$ absolutely closed? We do not know whether absolute
closure passes to, or from, direct products in general, so Proposition~\ref{prop:Onk}(2)
does not by itself reduce the question for $\mathcal{OT}_{n,k}$ to that for the factors.
\end{question}

\subsection*{Acknowledgement}
The authors thank Peter M.~Higgins for pointing out \cite[Ex.~4.1.10]{Hig} and for the
questions on $\mathcal{OT}_{n}$ and $\mathcal{OT}_{n,k}$ recorded above. The authors also acknowledge the use of
Claude (Anthropic), an AI assistant, for help with the \LaTeX\ formatting of this paper and
for suggesting Shoji's approach via self-injectivity \cite{Sh} as an alternative to the
approach of Higgins and Hall \cite[Ex.~4.1.10]{Hig}. The authors take full responsibility
for the content of the paper.

\end{document}